\pdfoutput=1
\documentclass[11pt,a4paper]{article}

\usepackage[T1]{fontenc}
\usepackage{lmodern}
\usepackage[english]{babel}
\usepackage{amsmath,amssymb,amsthm}
\usepackage[hmargin=26mm,vmargin=23mm]{geometry}
\usepackage{microtype}
\usepackage{tikz}
\usetikzlibrary{arrows.meta,decorations.pathreplacing}
\usepackage[hidelinks]{hyperref}
\hypersetup{
  pdftitle={A Sharp Bound on the Palindromic Length of Factors and Binary Extremal Words},
  pdfauthor={Georgii Khaziev}
}
\newtheorem{theorem}{Theorem}
\newtheorem{corollary}[theorem]{Corollary}
\newtheorem{lemma}{Lemma}

\DeclareMathOperator{\Pref}{Pref}
\DeclareMathOperator{\Fact}{Fact}
\newcommand{\PL}{\mathrm{PL}}

\title{A Sharp Bound on the Palindromic Length of Factors\\
       and Binary Extremal Words}
\author{Georgii Khaziev\textsuperscript{1,2}\\[5pt]
  \small\textsuperscript{1}Institute for Information Transmission Problems\\
  \small (Kharkevich Institute), Moscow, Russia\\[2pt]
  \small\textsuperscript{2}Central University, Moscow, Russia}
\date{\normalsize December 21, 2026}

\begin{document}
\maketitle

\begin{abstract}
Let $P(w)$ and $F(w)$ denote the suprema of the palindromic lengths of
the finite prefixes and factors of a word $w$, respectively.
Saarela (WORDS 2017) proved that $F(w)\le 2P(w)$ and asked whether this
bound could be improved by one. We answer this question affirmatively:
for every nonempty finite or infinite word with $P(w)<\infty$,
$F(w)\le 2P(w)-1$. The proof uses reflection of a cut inside a block
of an optimal palindromic factorization. Moreover, for every integer
$n\ge1$ we construct a finite binary word $w$ with $P(w)=n$ and
$F(w)=2n-1$. Consequently, the extremal bound is attained on every
alphabet of size at least two. A construction based on a word of
period six suffices for all $n\ge5$. The upper bound and the binary
sharpness result are formalized in Lean~4.
\end{abstract}

\section{Introduction and problem statement}

Let $\Sigma$ be a finite alphabet, let $w \in \Sigma^*$ be a finite word, and let $w^R$ denote its reversal. A word $p$ is called a \emph{palindrome} if $p = p^R$. The \emph{palindromic length} of $w$ is the minimum number of nonempty palindromes whose concatenation equals $w$:
\[
  \PL(w) = \min\bigl\{k : w = p_1 \cdots p_k,\; p_s = p_s^R,\; |p_s| > 0\bigr\}, \qquad \PL(\varepsilon) = 0.
\]
We index letters from zero and use $w[i:j]$ for the half-open
factor of length $j-i$ at positions $i,i+1,\ldots,j-1$.
Let $\Pref(w)$ and $\Fact(w)$ denote the sets of prefixes and contiguous factors of $w$, respectively, and define
\[
  P(w) = \max_{v \in \Pref(w)} \PL(v), \qquad F(w) = \max_{v \in \Fact(w)} \PL(v)
\]
(replacing the maximum with the supremum for infinite words).
For a nonempty finite word $v$, put
\[
  P^-(v)=\max_{0\le j<|v|}\PL(v[0:j]).
\]
Let $M_q(n)$ denote the maximum of $F(w)$ over finite and right-infinite
words over a $q$-letter alphabet satisfying $P(w)\le n$, and let
$M(n)=\sup_{q\ge1} M_q(n)$.
Allowing both finite and infinite words gives the same extremal value
as allowing finite words alone, since every factor of an infinite
word occurs in a finite prefix with no larger prefix bound.

In~\cite{saarela2017} (Lemma~6 and Theorem~7), A.~Saarela established the following fundamental inequality.

\begin{lemma}[Saarela~\cite{saarela2017}, Lemma~6]\label{lem:saarela}
For all finite words $a, b \in \Sigma^*$,
\[
  \PL(b) \le \PL(a) + \PL(ab).
\]
\end{lemma}

This immediately yields $F(w) \le 2P(w)$: for any factor $y = w[i:j]$, one has $\PL(y) \le \PL(w[0:i]) + \PL(w[0:j]) \le 2P(w)$. On the other hand, Example~9 in~\cite{saarela2017} constructs, for every $n \ge 2$, a periodic word $w = (AA^RBB^R)^\omega$ over an alphabet of size $2n - 2$ with $P(w) \le n$ and a factor $u = A^RBB^RAA^RB$ satisfying $\PL(u) = 2n - 1$. For $n = 1$, every nonempty prefix must be a palindrome, forcing $w$ to be unary and giving $M(1) = 1$. Thus, it was previously known that
\[
  2n - 1 \le M(n) \le 2n \qquad (n \ge 2).
\]
Saarela's open question (Question~3.6.17.2 in J.~Néraud's
survey~\cite{neraud2018}) asked whether there exists a word with
$P(w)\le n$ and $F(w)=2n$. His binary construction
(Example~11 in~\cite{saarela2017}) gives $M_2(n+3)\ge 2n-1$ for $n\ge2$.
The conjecture that aperiodic infinite words have factors of
unbounded palindromic length, posed in~\cite{fpz2013}, has since been proved by
Rukavicka~\cite{rukavicka2026}. Here we address the distinct
quantitative problem of the exact extremal value. We prove not only
the improved upper bound, but also its attainability over a binary
alphabet for every $n\ge1$.

\section{Sharper upper bound and proof}

\begin{theorem}\label{thm:main}
Let $w$ be a nonempty finite word with $P(w) = n \ge 1$. Then for every nonempty factor $w[i:j]$ ($0 \le i < j \le |w|$),
\[
  \begin{aligned}
  \PL(w[i:j]) &\le \PL(w[0:j])+\max\{0,P^-(w[0:j])-1\}\\
              &\le P(w)+\PL(w[0:j])-1\le2P(w)-1.
  \end{aligned}
\]
\end{theorem}

\begin{proof}
Set $v=w[0:j]$, $m=\PL(v)$ and $b=P^-(v)$. Since $j\ge1$, we have
$1\le m\le n$ and $0\le b\le n$. Fix an optimal factorization of the prefix $w[0:j]$ into $m$ nonempty palindromes:
\[
  w[0:j] = p_1 p_2 \cdots p_m,
\]
where $p_k = w[v_{k-1} : v_k]$ for a strictly increasing sequence of boundaries $0 = v_0 < v_1 < \dots < v_m = j$.

Because $v_0 = 0 \le i < j = v_m$, there is a unique index $r \in \{0, 1, \dots, m - 1\}$ such that $v_r \le i < v_{r+1}$. We consider two cases.

\smallskip\noindent\emph{Case 1: $i = v_r$.} Then $w[i:j] = p_{r+1} p_{r+2} \cdots p_m$ is a concatenation of $m - r$ palindromes. Hence
\[
  \PL(w[i:j]) \le m-r\le m\le m+\max\{0,b-1\},
\]
since $r\ge0$.

\smallskip\noindent\emph{Case 2: $v_r < i < v_{r+1}$.} Consider the straddling palindrome $p_{r+1} = w[v_r : v_{r+1}]$ and split it at position $i$:
\[
  p_{r+1} = u_1 u_2, \qquad u_1 = w[v_r : i], \qquad u_2 = w[i : v_{r+1}].
\]
Since $p_{r+1}$ is a palindrome, $u_1 u_2 = p_{r+1} = p_{r+1}^R = u_2^R u_1^R$. Therefore, the reversal $u_2^R$ coincides with the prefix of $p_{r+1}$ of length $|u_2| = v_{r+1} - i$:
\[
  u_2^R = w[v_r : i'], \qquad \text{where } i' = v_r + v_{r+1} - i.
\]
From $v_r < i < v_{r+1}$ we obtain $v_r < i' < v_{r+1} \le j \le |w|$, so $w[0 : i']$ is a proper prefix of $w[0 : j]$ (and in particular a prefix of $w$). This reflection is illustrated in Figure~\ref{fig:reflection}.

\begin{figure}[!htbp]
\centering
\begin{tikzpicture}[x=1cm,y=1cm,>=Stealth,font=\small]
  \draw (0,0) -- (12.5,0);
  \foreach \x/\lbl in {0/$0=v_0$,2.8/$v_r$,4.9/$i'$,7/$i$,9.1/$v_{r+1}$,12.5/$v_m=j$}{
    \draw (\x,0.11) -- (\x,-0.11) node[below] {\lbl};
  }
  \draw[line width=1.7pt] (2.8,0) -- (4.9,0) (7,0) -- (9.1,0);
  \node[above] at (1.4,0.07) {$p_1\cdots p_r$};
  \node[above] at (10.8,0.07) {$p_{r+2}\cdots p_m$};
  \node[above] at (3.85,0.07) {$u_2^R$};
  \node[above] at (8.05,0.07) {$u_2$};
  \draw[->,dashed] (8.05,0.62) to[bend right=23] (3.85,0.62);
  \draw[decorate,decoration={brace,amplitude=4pt}]
    (2.8,1.23) -- (9.1,1.23) node[midway,above=4pt] {$p_{r+1}$};
  \draw[decorate,decoration={brace,mirror,amplitude=4pt}]
    (0,-0.72) -- (4.9,-0.72) node[midway,below=4pt] {$w[0:i']$};
\end{tikzpicture}
\caption{Reflecting the suffix $u_2 = w[i:v_{r+1}]$ inside the palindrome $p_{r+1}$ maps it to $u_2^R = w[v_r:i']$, whose right endpoint defines the intermediate prefix $w[0:i']$. The figure shows $i'<i$; the argument does not require this ordering.}
\label{fig:reflection}
\end{figure}
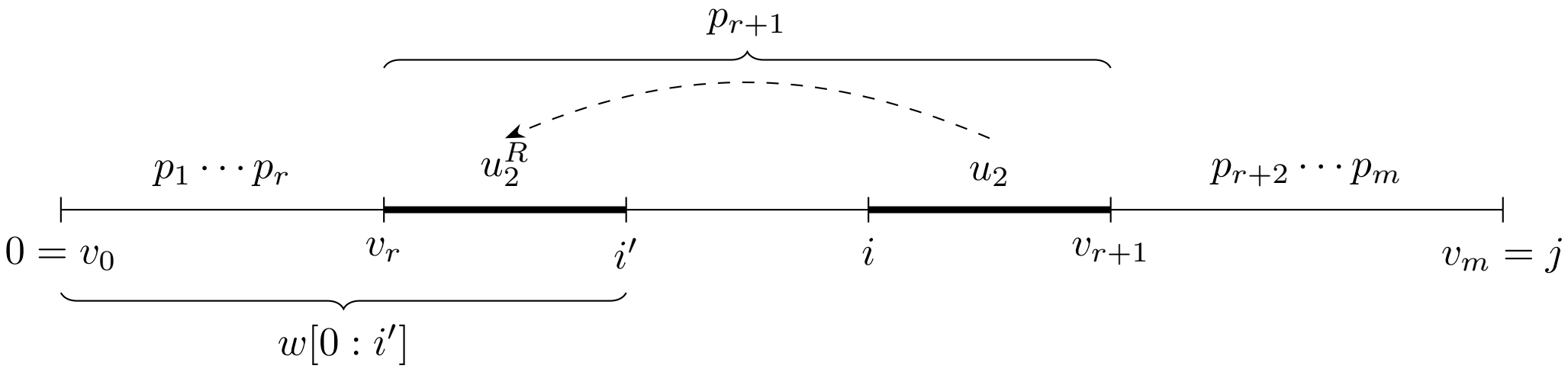

Since reversal preserves palindromic length, $\PL(u_2) = \PL(u_2^R) = \PL(w[v_r : i'])$. Applying Lemma~\ref{lem:saarela} to $a = w[0 : v_r]$ and $b = w[v_r : i']$ gives
\[
  \PL(u_2) = \PL(w[v_r : i']) \le \PL(w[0 : v_r]) + \PL(w[0 : i']).
\]
Here $w[0 : v_r] = p_1 \cdots p_r$ (or $\varepsilon$ if $r = 0$) is a concatenation of $r$ palindromes, so $\PL(w[0 : v_r]) \le r$;
moreover, $w[0:i']$ is a nonempty proper prefix of $v$, so
$1\le \PL(w[0:i'])\le b$. Consequently,
\[
  \PL(u_2) \le r+b.
\]
Finally, $w[i : j] = u_2 p_{r+2} \cdots p_m$, where $p_{r+2}, \dots, p_m$ are $m - r - 1$ palindromes. By subadditivity of palindromic length,
\begin{align*}
  \PL(w[i : j]) &\le \PL(u_2) + (m - r - 1) \\
                 &\le (r+b)+(m-r-1)=m+b-1.
\end{align*}
Since $b\ge1$ in this case, this proves the first inequality. The
remaining inequalities hold because $b\le n$, $n\ge1$, and $m\le n$.
\end{proof}

\begin{corollary}\label{cor:exact}
For every nonempty finite or infinite word $w$ with finite $P(w)$, one has $F(w) \le 2P(w) - 1$. For all integers $n \ge 1$, the extremal function is
\[
  M(n) = 2n - 1.
\]
\end{corollary}

\begin{proof}
For finite words, the bound follows directly from Theorem~\ref{thm:main}. If $w$ is infinite with $P(w) = n < \infty$, then any factor $w[i:j]$ lies in the finite prefix $w[0:j]$, which satisfies $P(w[0:j]) \le n$; hence $\PL(w[i:j]) \le 2n - 1$ and $F(w) \le 2n - 1$. Combining this with the lower bound $M(n) \ge 2n - 1$ ($n \ge 2$, Example~9 in~\cite{saarela2017}) and $M(1) = 1$ yields $M(n) = 2n - 1$ for all $n \ge 1$.
\end{proof}

\section{Binary extremal words}\label{sec:binary}

\begin{theorem}\label{thm:binary}
For every integer $n\ge1$, there exists a nonempty finite binary word
$W$ with $P(W)=n$ and $F(W)=2n-1$. In particular,
\[
  M_q(n)=2n-1 \qquad(q\ge2,\ n\ge1).
\]
\end{theorem}

\subsection{An embedding lemma}

\begin{lemma}\label{lem:embedding}
Let $n\ge1$ and let $A,B$ be finite words with $A\ne\varepsilon$,
$P^-(A)\le n-1$ and $P(B)\le n-1$. Then
$W=AA^RB$ satisfies $P(W)\le n$. If, in addition,
$\PL(A^RB)=2n-1$, then $P(W)=n$ and $F(W)=2n-1$.
\end{lemma}

\begin{proof}
A proper prefix of $A$ has palindromic length at most $n-1$.
The word $A$ itself has palindromic length at most $n$, by appending its
last letter to a proper prefix. Every prefix of $AA^R$ longer than
$A$ has the form $XYY^R$, where $A=XY$ and $Y\ne\varepsilon$.
As $X$ is a proper prefix of $A$ and $YY^R$ is a palindrome, its
palindromic length is at most $P^-(A)+1\le n$. Finally, every
longer prefix of $W$ consists of the palindrome $AA^R$ followed by
a prefix of $B$; its palindromic length is at most $1+P(B)\le n$.
Thus $P(W)\le n$. If $\PL(A^RB)=2n-1$, then
\[
  2n-1\le F(W)\le 2P(W)-1\le 2n-1,
\]
where the middle inequality follows from Corollary~\ref{cor:exact}.
Equality holds throughout.
\end{proof}

For $n=1$, take $W=0$. For $n=2$, take $W=0010011$; the
palindromic lengths of its prefixes (including the empty prefix) are
$0,1,1,2,2,1,2,2$, and its suffix $010011$ has palindromic length~$3$.
The upper bound and these values establish the claim for $n=2$.
For $n=3,4$, the pairs in Table~\ref{tab:small} satisfy the hypotheses of
Lemma~\ref{lem:embedding}. The entries can be checked using the
recurrence below.

\begin{table}[!htbp]
\centering
\caption{Pairs for the construction $W=AA^RB$ when $n=3,4$.}
\label{tab:small}
\begin{tabular}{c|cc|ccc}
$n$ & $A$ & $B$ & $P^-(A)$ & $P(B)$ & $\PL(A^RB)$\\\hline
3 & \texttt{110100} & \texttt{00101} & 2 & 2 & 5\\
4 & \texttt{1001101001} & \texttt{011001011} & 3 & 3 & 7
\end{tabular}
\end{table}

\subsection{Palindromic length in words of period six}

For a binary block $s$ of length six, let
$D_s(j)=\PL(s^\omega[0:j])$ and let $L_s(j)$ be the set of lengths
of nonempty palindromic suffixes of $s^\omega[0:j]$. Choosing the
last block of an optimal palindromic factorization gives
\begin{equation}\label{eq:dp}
 D_s(0)=0,\qquad
 D_s(j)=1+\min_{\ell\in L_s(j)} D_s(j-\ell)\quad(j\ge1).
\end{equation}
The identical recurrence applies to prefixes of any finite word.

Consider the four blocks
\[
 s_1=010110,\quad s_2=001101,\quad s_3=100101,\quad s_4=101100.
\]
By inspecting the six starting positions modulo six, one checks that
none of their periodic infinite words contains a palindrome of length
five or six. A palindrome of greater length would contain a central
palindrome of length five (odd length) or six (even length), so the
length of every palindrome is at most four. In particular,
$L_s(j)\subseteq\{1,2,3,4\}$ and, for $j\ge4$,
$L_s(j+6)=L_s(j)$.

Table~\ref{tab:dp} lists the initial values given by
\eqref{eq:dp}. It provides $D_s(j+6)=D_s(j)+2$ for
$24\le j\le27$. Suppose inductively that the identity holds for
all indices from $24$ to $j-1$, where $j\ge28$. For every
$\ell\in L_s(j)$ we have $24\le j-\ell<j$. Using the
periodicity of $L_s$ and the recurrence,
\begin{align*}
 D_s(j+6)&=1+\min_{\ell\in L_s(j)}D_s(j-\ell+6)\\
         &=1+\min_{\ell\in L_s(j)}(D_s(j-\ell)+2)=D_s(j)+2.
\end{align*}
Consequently, for every $h\ge4$ and $0\le r<6$,
\begin{equation}\label{eq:closed}
 D_s(6h+r)=2h+c_s(r),
\end{equation}
where the offset vectors (indexed by $r=0,\ldots,5$) are
\[
 c_{s_1}=c_{s_2}=(0,1,1,1,2,2),\qquad
 c_{s_3}=c_{s_4}=(0,0,0,1,1,1).
\]
The offsets are nondecreasing and each new period starts at a value
no smaller than the previous period ends. The values below index
$24$ are at most $8$ in all four rows. It follows that
\begin{equation}\label{eq:running}
 P(s^\omega[0:j])=D_s(j)\qquad(j\ge24)
\end{equation}
for each of the four blocks.

\begin{table}[!htbp]
\centering
\small
\caption{Initial values of $D_s(j)$. Each tuple lists the consecutive
values in its indicated index interval.}
\label{tab:dp}
\setlength{\tabcolsep}{4pt}
\begin{tabular}{c|cccc}
$j$ & $010110$ & $001101$ & $100101$ & $101100$\\\hline
$0$--$5$ & $0,1,2,1,2,2$ & $0,1,1,2,2,2$ & $0,1,2,2,1,2$ & $0,1,2,1,2,2$\\
$6$--$11$ & $3,3,3,4,4,5$ & $3,3,4,3,4,4$ & $3,3,2,3,4,3$ & $3,2,3,4,4,3$\\
$12$--$17$ & $4,5,5,5,6,6$ & $4,5,5,5,6,6$ & $4,4,5,5,5,6$ & $4,5,4,5,5,6$\\
$18$--$23$ & $6,7,7,7,8,8$ & $6,7,7,7,8,8$ & $6,7,6,7,7,7$ & $6,6,7,7,8,7$\\
$24$--$29$ & $8,9,9,9,10,10$ & $8,9,9,9,10,10$ & $8,8,8,9,9,9$ & $8,8,8,9,9,9$\\
$30$--$33$ & $10,11,11,11$ & $10,11,11,11$ & $10,10,10,11$ & $10,10,10,11$
\end{tabular}
\end{table}

\subsection{The construction for all \texorpdfstring{$n\ge5$}{n >= 5}}

Let $T=(010110)^\omega$ and define
\[
 A=\bigl(T[0:3n-2]\bigr)^R,\qquad
 B=T[3n-2:6n-5],\qquad W=AA^RB.
\]
Then $A^RB=T[0:6n-5]$. Since $6n-5=6(n-1)+1$ and $n-1\ge4$,
equation~\eqref{eq:closed} gives
\[
 \PL(A^RB)=D_{s_1}(6n-5)=2n-1.
\]
It remains to bound the prefix palindromic lengths of $A$ and $B$.
For $n=2k$, the word $A$ is the prefix of length $6k-2$ of
$(101001)^\omega$, the letterwise complement of $s_1^\omega$, and
$B$ is the prefix of length $6k-3$ of $s_3^\omega$.
For $n=2k+1$, the word $A$ is the prefix of length $6k+1$ of
$s_2^\omega$, and $B$ is the prefix of length $6k$ of $s_4^\omega$.
These phase relations follow directly from the reversal of a prefix
and the starting index $3n-2$ of $B$ modulo six.

Complementing a binary word preserves palindromic length. Hence,
writing $J=3n-3$, we obtain
\[
 (P^-(A),P(B))=
 \begin{cases}
 (P(s_1^\omega[0:J]),P(s_3^\omega[0:J])),& n\text{ even},\\
 (P(s_2^\omega[0:J]),P(s_4^\omega[0:J])),& n\text{ odd}.
 \end{cases}
\]
For $5\le n\le8$, the corresponding indices are $12,15,18,21$;
taking the maxima of the relevant rows of Table~\ref{tab:dp} up to
these indices gives $n-1$ in both components.
For $n\ge9$, equation~\eqref{eq:running} applies because $J\ge24$.
When $n=2k$, $J=6(k-1)+3$, so both applicable rows of
\eqref{eq:closed} give $2(k-1)+1=n-1$.
When $n=2k+1$, $J=6k$, so both applicable rows give $2k=n-1$.
Thus in all cases $P^-(A)=P(B)=n-1$.

Lemma~\ref{lem:embedding} now yields $P(W)=n$ and $F(W)=2n-1$.
This, together with the small witnesses and Corollary~\ref{cor:exact},
proves Theorem~\ref{thm:binary}: the binary alphabet embeds injectively
in every alphabet of size $q\ge2$, and relabeling by an injection
preserves palindromic factorizations and their minimum lengths.

\section{Role of the intermediate prefix constraint}

Saarela's original bound $2n$ arises from applying Lemma~\ref{lem:saarela} directly to the endpoints $w[0:i]$ and $w[0:j]$ without constraining intermediate prefixes between $0$ and $j$. Without that constraint, equality $\PL(y) = \PL(x) + \PL(xy) = 2n$ is indeed attainable.

For instance, take $n = 2$ and $w = \texttt{abcbad}$ with $x = \texttt{ab}$ and $y = \texttt{cbad}$:
\[
  \PL(\texttt{ab}) = 2, \qquad \PL(\texttt{abcbad}) = \PL((\texttt{abcba})(\texttt{d})) = 2, \qquad \PL(\texttt{cbad}) = 4.
\]
Here $v_0 = 0$, $v_1 = 5$, $v_2 = 6$, position $i = 2$ falls inside $p_1 = \texttt{abcba}$, and the reflected position is $i' = 0 + 5 - 2 = 3$. The intermediate prefix $w[0:3] = \texttt{abc}$ has palindromic length $3 > 2$, violating $P(w) \le 2$.
The proof of Theorem~\ref{thm:main} shows why bounding all prefixes
by $n$, rather than only the two endpoint prefixes, yields the sharper
estimate: the reflected prefix is the additional prefix needed in the proof.

\section{Discussion}

The proof also restricts where equality can occur. Suppose that $P(w)=n\ge 2$
and $\PL(w[i:j])=2n-1$. Then $\PL(w[0:j])=n$ by Theorem~\ref{thm:main}.
In every optimal palindromic factorization of $w[0:j]$, the cut at $i$
must lie strictly inside a block, since a cut between blocks would give
at most $n$ palindromes. Reflecting the cut within that block gives
$\PL(w[i:j])\le\PL(w[0:i'])+n-1$, so the earlier prefix $w[0:i']$
must also have palindromic length $n$.

Theorem~\ref{thm:binary} shows that an alphabet of size two suffices
for exact sharpness independently of $n$. On a unary alphabet every
nonempty word is a palindrome, so $M_1(n)=1$ for $n\ge1$.
Thus for $n\ge2$ two letters are necessary and sufficient.
The binary construction for $n\ge5$ has length
$|W|=2(3n-2)+(3n-3)=9n-7$; determining the minimum length of such a
binary witness is a separate extremal problem.

\section*{Formalization}

The accompanying file \texttt{SharpFactorPalindromicLength.lean}
contains a Lean~4 formalization of the upper bound and the binary
construction. The definitions of palindromic length are justified by
\texttt{PL\_spec\_exists} and \texttt{PL\_le\_of\_factorization}.
The main results correspond to \texttt{lemma\_2\_slice},
\texttt{theorem\_1\_upper\_bound\_finite},
\texttt{theorem\_1\_upper\_bound\_infinite},
\texttt{binaryWitness\_spec}, and \texttt{theorem\_1\_Mq};
\texttt{equality\_case\_reflection} formalizes the discussion of
the equality case. The file contains the recurrence, finite tables
and inductive extension to arbitrary $n$, not just a bounded search.

\paragraph*{AI statement.}

The proof of Theorem~\ref{thm:main} was obtained with the help of Google~Gemini~4~Neon.

\end{document}